\documentclass{amsart}

\usepackage[british,UKenglish]{babel}
\usepackage{graphicx}         
\usepackage{fancyhdr}
\usepackage{rotating}
\usepackage{amsmath}
\usepackage{amssymb}
\usepackage{amsthm}
\usepackage{tikz}
\usepackage{url}
\usepackage{enumerate}
\usepackage{mathtools}
\usepackage{setspace}
\usepackage{color}
\usepackage[normalem]{ulem}
\usetikzlibrary{positioning}

\newtheorem*{notation*}{Notation}
  \newenvironment{proofclaim}{\begin{proof}[Proof of claim]}{\end{proof}}

\newtheorem{innercustomthm}{Theorem}
\newenvironment{customthm}[1]
  {\renewcommand\theinnercustomthm{#1}\innercustomthm}
  {\endinnercustomthm}
  
\usepackage{environ}
\newcounter{quote}

\NewEnviron{myquotenumber}{\vspace{3ex}\par
\refstepcounter{quote}
\hfill\parbox{\dimexpr \textwidth--2cm}
{\centering\small\textit{\BODY}}
\hfill\llap{(\thequote)}\vspace{2ex}\par}

\newtheorem{theorem}{Theorem}[section]
\newtheorem{lemma}[theorem]{Lemma}
\newtheorem{fact}[theorem]{Fact}
\newtheorem*{theorem*}{Theorem}
\newtheorem*{maintheorem*}{Main Theorem}
\newtheorem*{lemma*}{Lemma}
\newtheorem{corollary}[theorem]{Corollary}
\newtheorem{propo}[theorem]{Proposition}
\theoremstyle{definition}

\newtheorem{definition}[theorem]{Definition}
\newtheorem{remark}[theorem]{Remark}
\newtheorem*{remark*}{Remark}

\newtheorem{claim}{Claim}
\newtheorem*{claim*}{Claim}
\newtheorem{example}{Example}

\newcommand{\N}{\mathbb{N}}
\newcommand{\M}{\mathfrak{M}}

\newcommand{\wt}{\widetilde}
\newcommand{\Mgp}{$\wt{\M}_c$--group}
\newcommand{\Mcc}{$\wt{\M}_c$--condition}
\newcommand{\ls}{\lesssim}
\newcommand{\unif}{\operatorname{unif}}

\title[A Fitting Theorem for $\wt{\M}_c$--groups]{A Fitting Theorem for Groups with a DCC on Centralizers}

\author[N Hempel]{Nadja Hempel}
\address{Heinrich Heine University D\"{u}sseldorf}
\email{nadja.valentin@hhu.de}

\author[U. Karhum\"{a}ki]{Ulla Karhum\"{a}ki$^\dagger$}
\address{Universit\'{e} Claude Bernard Lyon 1;  Institut Camille Jordan}
\email{karhumaki@math.univ-lyon1.fr}

\thanks{$^\dagger$Karhum\"{a}ki is supported by ANR project MAS (ANR-25-CE40-5294).}

\begin{document}

\begin{abstract} The subgroup generated by all nilpotent normal subgroups in a group with the descending chain condition on centralizers up to finite index is nilpotent. 
\end{abstract}

\maketitle

\section{Introduction}For any group $G$, the subgroup generated by all nilpotent normal subgroups is called the \emph{Fitting subgroup} of $G$ and is denoted by $F(G)$. By Fitting's theorem, the Fitting subgroup of a finite group is nilpotent. In an infinite group, the union of an ascending chain of normal nilpotent subgroups may have unbounded nilpotency class, so the Fitting subgroup of an arbitray infinite group need not be nilpotent itself. It is therefore an interesting question under which constraints one is able to secure nilpotency.

For groups with the chain condition on centralisers, so called \emph{$\M_c$--groups}, nilpotency of the Fitting subgroup is known: first a partial answer was given by  Bryant in 1979 \cite{Bryant1979}, as he shows the periodic group case. The subject had a revival, when model theory entered the picture. Often model theoretic tameness conditions force chain conditions on centralizer. For example groups with a stable first-order theory are $\M_c$--groups. Poizat and Wagner \cite{PoizatWagner1993,Wagner1995Fitting} showed in the early and mid 90's that the Fitting group of such groups is nilpotent, which was further generalized by Derakhshan and Wagner \cite{Derakhshan-Wagner1997} in 1997 to all $\M_c$-groups. In this paper, we generalize this result to a wider class of groups, namely to any group fulfilling the following weaker chain condition on centralizers: a group $G$ satisfies the \emph{\Mcc} if there is $m< \omega$ such that there are no $(g_i: i \leqslant m)$ in $G$ so that $|C_G(g_j: j < i): C_G(g_j: j \leqslant i)|\geqslant m$ for all $i \leqslant m$. One can think of this notion as `there is no infinite descending chain of centralizers up to finite index'. This notion is inspired by groups with a so-called simple first-order theory, in which it holds.

The above mentioned chain conditions on centralizers are \emph{not}, in general, preserved under passage to (definable) sections. This is a major obstacle when studying groups with such chain conditions, as is visible in the history of the results relating the nilpotency of the Fitting subgroup. For example, in the $\mathfrak{M}_c$--context, the model-theoretic stability assumption ensures that definable sections are again $\mathfrak{M}_c$--groups which is used in their proofs. In the $\widetilde{\mathfrak{M}}_c$--setting, Palac\'{i}n and Wagner \cite{PalacinWagner2016} showed that the Fitting subgroup of any group in a simple first-order theory is nilpotent; again, model-theoretic simplicity ensures, in particular, that the relevant definable sections remain \Mgp s. This result is generalized by the first author in \cite{Hempel2020}, as she showed that in any \emph{definably hereditarily \Mgp}, that is, in a group whose definable sections are \Mgp s, the Fitting subgroup is nilpotent. We warn the reader that terminology has changed since then: while in \cite{Hempel2020} Hempel works throughout with definably hereditarily \Mgp s, she calls them simply \Mgp s. 

Following the general strategy of Derakhshan and Wagner in \cite{Derakhshan-Wagner1997}, where the authors address the failure of the $\mathfrak{M}_c$--condition to pass to sections, and using tools from `almost group theory' presented in \cite{Hempel2020} we generalize Hempel’s result by removing the definably hereditary assumption:

\begin{customthm}{\ref{Thm_main}}The Fitting subgroup of any \Mgp\ is nilpotent.\end{customthm}

We would like to mention that a) the definition of (definably hereditarily) \Mgp s has a model-theoretic motivation and b) all papers preceeding this one (that we are aware of) on (definably hereditarily) \Mgp s have a model-theoretic flavor. This paper however is purely group-theoretic. We believe that few words should be said about this. 

Many fundamental notions in model theory, such as already mentioned stability and simplicity, are defined using forbidden combinatorial patterns within the definable sets. In groups such forbidden patterns rapidly impose Noetherian properties: in stable groups the length of any descending chain of intersections of uniformly definable subgroups is bounded and in model-theoretically simple groups this is true when additionally each member in the chain is of unbounded index in its predecessor. Concentrating to centralizers, these chain conditions are precisely the $\mathfrak{M}_c$-- and $\widetilde{\mathfrak{M}}_c$--conditions. Indeed, model-theoretically simple groups are the core examples of \Mgp s (and the only ones the authors were aware of when starting this project). Standard compactness argument shows that if $H$ is an elementary extension of an \Mgp, then there is no infinite descending chain of centralizers $C_H(h_j : j < i)$ in $H$, indexed by $i < \omega$, in which each term has infinite index in its predecessor. This sometimes simplifies arguments (e.g. Fact~\ref{lemma:McStableUnderFiniteIndex} is trivially true with this is mind) but we won't use this convention in this paper.

 While definably hereditarily \Mgp s and model-theoretically simple groups are closely related, they are studied using different techniques: while in the simple theory context one has a whole catalog of model-theoretic tools at hand, in merely definably hereditarily \Mgp s we can only use `almost group theory' methods which were developed in \cite{Hempel2020}. One of the most important observations in \cite{Hempel2020} is that Symmetry of the almost centralizers \cite[Theorem 2.17]{Hempel2020} holds for (unions of type-)definable subgroups; the proof uses model-theoretic arguments and cannot be generalized to arbitrary subgroups. Indeed, Symmetry of the almost centralizers does \emph{not} hold in general, as pointed out in \cite[Example 1]{Hempel2020}. In this paper, we prove that Symmetry of the almost centralizers holds for arbitrary subgroups when the commensurability is uniform in the almost centralizers (Lemma~\ref{lemma_SpecialImmetry}); in particular for all subgroup of \Mgp. Although our proof of Lemma~\ref{lemma_SpecialImmetry} is inspired by that of \cite[Theorem 2.17]{Hempel2020}, we only use group-theoretic arguments. Moreover, the new result recovers the old one and we believe that Lemma~\ref{lemma_SpecialImmetry} is the right and final version of Symmetry of the almost centralizers. The work around Lemma~\ref{lemma_SpecialImmetry} made it clear to the us that the current paper can and should be written purely in group-theoretic terms.

We list necessary old and new preliminaries in Section~\ref{sec:backgroun}. Section~\ref{sec:MainThm} is dedicated to the proof of Theorem~\ref{Thm_main}.

\subsection*{AI disclosure}The question we address in this paper was already considered by the first author in her PhD thesis. The strategy of the proof was formed during the Summer 2026 when the authors worked together in Lyon, and the first draft of the paper, with a full proof, was ready soon after. All this was done without use of AI; as is the final writing.

ChatGPT-5.6 was used in the following way. \begin{enumerate}[(1)]
    \item It provided Example~\ref{example-mctilde}.
    \item We verified the arguments with it. It pointed out that one notation needs clarification and related to this, the proof of Lemma~\ref{lemma_SpecialImmetry} was missing an argument in the end. Namely, in our preliminary version we did not argue that the commensurability is uniform in $\wt C_K(H)$. This is \emph{not} used in the proof of the main theorem as our set-up forces uniform commensurability in all almost centralizers; however, the argument is needed for the precise formulation of Lemma~\ref{lemma_SpecialImmetry}.
\end{enumerate}

\section{Prerequisites}\label{sec:backgroun}We first fix our (standard) notation. We write $[g,h]=g^{-1}h^{-1}gh$. Repeated commutators are given by $$[g,_0 h]=g \,\, {\rm and} \,\, [g,_{n+1} h]=[[g,_n h], h]$$ and lower central series of a group $G$ are denoted by $\gamma_n(G)$. 

Given subgroups $N$ and $H \leqslant N_G(N)$ of $G$ and $n\in N_G(N)$, we let $C_H(n/N)$ denote the subgroup of $H$ which contains all elements $h\in H$ such that $hnN=nhN$. When $N$ is normal in $G$ the \emph{iterated centralizers} of $A\subseteq G$ modulo $N$ are defined inductively via $C^0_G(A/N)=N$ and $$C^{n+1}_G(A/N)=C_G\Big(A/C^{n}_G(A/N)\Big) \cap \bigcap_{\ell \leqslant n} N_G(C^{\ell}_G(A/N)).$$ It is not hard to see that $$C^n_G(\langle A\rangle/N)=C_G^n(A/N).$$ First note inductively that $C_G^{n-1}(A/N)\leqslant C_G^n(A/N) $ for all $n \geqslant 1$ and that $A\subseteq N_G(C_G^n(A/N))$ for all $n\geqslant 0$. Then use induction again. In the inductive step, as $\langle A\rangle\leqslant N_G(C_G^n(A/N)),$ one may work in the quotient \(N_G(C_G^n(A/N))/C_G^n(A/N)\), where centralizers of $A/C_G^n(A/N)$ and $\langle A \rangle/C_G^n(A/N)$ agree. By the induction hypothesis, all the remaining normalizer terms in the definitions of $C_G^{n+1}(A/N)$ and $C_G^{n+1}(\langle A\rangle/N)$ coincide, so we get the claimed equality.

Finally note that for $N \leqslant K \unlhd G$ the iterated centralizers simplify to $$C^{n+1}_G(K/N)=C_G\Big(K/C^{n}_G(K/N)\Big)$$ and that $Z_n(G)=C^n_G(G),$ where $Z_n(G)$ is the usual $n$-th centre of $G$.

\subsection{Tildification}Let $G$ be a group, and $H, K \leqslant G $ be subgroups. The group $H$ is said to be \emph{almost contained} in $K$, written $H \ls K$, if $H \cap K$ has finite index in $H$. The subgroups $H,K \leqslant G$ are \emph{commensurable} if both $H \ls K$ and $K \ls H$. This is denoted by $H \sim K$.

\begin{definition}
Let $G$ be a group, and $H, K,N \leqslant G $ with $K,H \leqslant N_G(N)$.  We define the following:
\begin{enumerate}[(1)]
  
    \item The subgroup $\wt C_K(H/N) = \{k\in K: H \sim C_H(k/N)\}$ is the \emph{almost centralizer} of $H$ in $K$ modulo $N$.

    \item The \emph{iterated almost centre} of $G$ is inductively defined as  \[
        \wt Z_0(G) ={1} \quad \text{and} \quad \wt{Z}_{i+1}(G)=\wt{C}_G(G/\wt Z_i(G)) \text{ for } i\geqslant 0
        \]
        We write $\wt Z(G)$ for $\wt  Z_1(G)$.
\end{enumerate}
\end{definition}

We use the following fact repeatedly in our proofs (often without referring to it again). It appears without a proof already in \cite[Proposition 2.11(6)]{Hempel2020}; here we write the easy proof.

\begin{fact}\label{fact:centerless}Let $G$ be a group. \begin{enumerate}
\item If $\widetilde{Z}(G)$ is finite then $\widetilde{Z}(G/\widetilde{Z}(G))=1$.
\item Suppose $K \leqslant G$, $H\leqslant K$ of finite index, and $F \unlhd G$ finite. Then $\widetilde{C}_G(H)=\widetilde{C}_G(K)=\widetilde{C}_G(K/F)$.
\end{enumerate}
\end{fact}
\begin{proof}We just prove (2) as (1) rapidly follows. 

Clearly it is enough to observe that $\widetilde{C}_G(K/F) \leqslant \widetilde{C}_G(K)$. Let $x \in \widetilde{C}_G(K/F)$. Then $|K:C_K(x/F)|<\infty$. Now the conjugacy class $x^{C_K(x/F)}$ is contained in the finite set $xF$, so we obtain $|C_K(x/F): C_K(x)| < \infty$. Whence $|K:C_K(x)|<\infty$ and $x\in \widetilde{C}_G(K)$. 
\end{proof}

We say that \emph{commensurability is uniform} in $\wt{C}_K(H)$ if there is some $m\in \mathbb{N}$ so that if $H  \sim  C_H(k)$ then $|H : C_H(k)| < m$. We write $\wt{C}_K(H)=\wt{C}_K^{\unif}(H)$ to express that the commensurability is uniform in $\wt{C}_K(H)$. Moreover we write 
    \[
    K \ls \wt{C}_G^{\unif}(H)
    \]
to express that the almost centralizer $\wt{C}_K(H)$ has finite index in $K$ and that the commensurability is uniform in $\wt{C}_K(H)$. Similarly, we denote $K \leqslant  \wt{C}_G^{\unif}(H)$ to express that $K \leqslant \wt{C}_G(H)$ and the commensurability is uniform in $\wt{C}_K(H)$.

\begin{fact}[{\cite[Theorem 2.27]{Hempel2020}}]\label{item_GenVonNeumannThm} Let $G$ be a group, and $H, K\leqslant G $. Suppose that
\begin{itemize}
\item  $H$ normalizes $K$;
\item  $H \leq \wt C_G(K)$;
\item $K \leq \wt C_G^{\unif}(H)$. 
\end{itemize}
Then the group $[K,H]$ is finite.
\end{fact}

\begin{fact}[{\cite[Lemma 4.1]{Neumann54}}]\label{Fact_CoverByUnionOfCosets}
Let $G$ be a group, $(H_i: i <  n)$ be sequence of subgroups of index at least $n+1$ and $(g_i: i \in n)$ a sequence of elements of $G$. Then     \[
    G \neq \bigcup_{0 \leq i < n} g_i H_i.
    \]\end{fact}

Next, we establish a special case of Symmetry \cite[Theorem 2.17]{Hempel2020}.

\begin{lemma}[Symmetry]\label{lemma_SpecialImmetry}
Let $G$ be a group, and $H, K\leqslant G$. Then
    \[ 
    H \ls \wt C_G^{\unif}(K) \quad \iff \quad  K \ls \wt C_G^{\unif}(H).
    \]\end{lemma}

\begin{proof} Assume that $H\lesssim \widetilde C_G^{\unif}(K).$ Set $n:=|H:\widetilde C_H(K)|$ and let \(\{h_\ell:\ell<n\}\) be a set of representatives of the distinct cosets of $\widetilde C_H(K)$ in $H$. By uniform commensurability there is $d\in\mathbb N$ so that $|K:C_K(h)|<d$ for every $h\in \widetilde C_H(K)$.  Consider the set $$C:=\{k\in K : |H  : C_H(k)|<n \cdot {d \choose 2}+1 \}\subseteq \widetilde C_K(H).$$ Then suppose, towards a contradiction, that $K$ is not covered by fewer than $d$ left translates of $C$. Then we may choose $k_1,\ldots,k_{d} \in K$ so that for all $1 \leqslant i\neq j\leqslant d$, $$|H:C_H(k_i^{-1}k_j)|\geqslant n \cdot {d \choose 2}+1.$$ There are $n\binom d2$ cosets of the form $h_\ell C_H(k_i^{-1}k_j),$ where $1\leqslant i<j\leqslant d, \ell<n$, and Fact~\ref{Fact_CoverByUnionOfCosets} ensures that these cosets cannot cover $H$. So we can find
\[
h\in H\setminus
\bigcup_{\substack{1\leqslant i<j \leqslant d\\ \ell<n}}
h_\ell C_H(k_i^{-1}k_j).
\] For every $1 \leqslant i<j \leqslant d$ and $\ell<n$, $h^{-1}h_\ell\notin C_H(k_i^{-1}k_j).$ So $k_i^{-1}k_j\notin C_K(h^{-1}h_\ell)$ which means that the elements $k_1,\ldots,k_{d}$ lie in distinct cosets of $C_K(h^{-1}h_\ell)$ in $K$. In particular, for every $\ell<n$, $h^{-1}h_\ell\notin\widetilde C_H(K).$ So $h\notin h_\ell\widetilde C_H(K)$ for every $\ell<n$, contradicting the fact that the $h_\ell$'s represent all the distinct cosets of $\widetilde C_H(K)$ in $H$. 

Above we have shown that $K=\bigcup_{j \leq d} k_j C$; in particular $K \ls \wt C_G(H).$ To obtain $K \ls \wt C_G^{\unif}(H)$ it remains to show that the commensurability is uniform in $\wt C_K(H)$. 
After removing the $k_s$'s that do not belong to $ \wt C_K(H)$, we have that
    \[
    \wt C_K(H)=\bigcup_{i \in I} k_i C
    \]
for some $I \subset \{1, \dots, d\}$. Note that  $k_i \in \wt C_K(H)$ for all $i \in I$.
For $k\in \wt C_K(H)$ write $k=k_ic$ for $c\in C$ and $i \in I$. Now $$|H:C_H(k)| \leqslant |H:C_H(k_i)|\cdot |H:C_H(c)| \leqslant |H:C_H(k_i)|\cdot  \left( n \cdot {d \choose 2}+1 \right) .$$ As the $k_i$'s live in $\wt C_K(H)$, choosing $\ell:= {\rm max}_{i \in I} |H:C_H(k_i)| < \infty$, we obtain uniform commensurability for $\wt C_K(H)$. 

The reverse implication follows by interchanging \(H\) and \(K\).
\end{proof}

\begin{remark} Let $G$ be a group, $H,K \leqslant G$. One easily sees that the proof of Lemma~\ref{lemma_SpecialImmetry} actually shows that there are $d,n \in \mathbb{N}$ so that, setting 
$$C=\{h\in H : |K:C_K(h)|< d \} ,\quad  D=\{k\in K : |H:C_H(k)|< n \binom d 2 +1 \} \subseteq G,$$ 
if $H$ is covered by fewer than $n$ left translates of $C$, then $K$ is covered by fewer than $d$ left translates of $D$.\end{remark}

\subsection{\Mgp s} Throughout the rest of the paper, we consider groups satisfying the following chain condition.

\begin{definition}
Let $G$ be a group.
\begin{enumerate}[(1)]
\item We say that $G$ satisfies the \emph{\Mcc} if there is $m< \omega$ such that there are no $(g_i: i \leqslant m)$ in $G$ so that $|C_G(g_j: j < i): C_G(g_j: j \leqslant i)|\geqslant m$ for all $i \leqslant m$.

\item If $G$ satisfies the \Mcc, we say that $G$ is an \emph{\Mgp}.
\end{enumerate}
\end{definition}

Note that if $G$ is an \Mgp\ then for any $X\subseteq G$ the commensurability is uniform in $\wt{C}_G(X)$, if necessary, see \cite[Lemma 4.4]{Wagner2020}.

Let us note that being an \Mgp~\emph{is} preserved under finite quotients:
\begin{fact}\label{lemma:McStableUnderFiniteIndex} Let $G$ be an \Mgp\,and $F$ be a finite normal subgroup. Then $G/F$ remains an \Mgp.
\end{fact}

\begin{proof} Let $m$ be the integer for which $G$ satisfies the \Mcc. We show that the \Mcc\ for $G/F$ is witness by $m'=|F|^m\cdot m$. To do so, we let $g_0, \ldots, g_{m'}$ be any elements in $G$. By the \Mcc\ for $G$ there is $i \leqslant m$ so that $$|C_G(g_j: j < i): C_G(g_j: j \leqslant i)|< m.$$ 
Noting that $$|C_G(g_jF: j < i)/F: C_G(g_jF: j \leqslant i)/F|=|C_G(g_jF: j < i):C_G(g_jF: j \leqslant i)|,$$ 
and
$$|C_G(g_jF: j < i) : C_G(g_j: j < i)| \leq |F|^i,$$ 
we obtain $$|C_G(g_jF: j < i):C_G(g_j: j \leqslant i)|\leqslant  |F|^i \cdot m\leqslant  m'.$$
In particular
$$|C_{G/F}(g_jF: j < i):C_{G/F}(g_jF: j \leqslant i)|\leqslant   m'.$$
This shows that $G/F$ is an \Mgp.
\end{proof}

Recall from the introduction that in \cite{Hempel2020} the first author studies groups in which definable sections satisfy the $\wt {\mathfrak{M}}_c$-condition and calls such groups simply \Mgp s. As noted in  \cite{Hempel-Karhumaki2026}, the terminology we use here is more natural (and is the one used in several other papers which appeared after \cite{Hempel2020}). With this in mind it is worth noting that the class of \Mgp s is wider than that of definably hereditarily \Mgp s. We remind the reader that the example we wrote down below is provided by an LLM. 

\begin{example}\label{example-mctilde}We give an example of an \Mgp\ $G$ (in fact it is an $\mathfrak{M}_c$-group) which has a definable central normal subgroup $N$ so that $G/N$ is not an \Mgp.

Fix an odd prime $p$. First consider the elementary abelian $p$-group $$V:=\bigoplus_{i < \omega} ( \mathbb{F}_px_i \oplus \mathbb{F}_p y_i).$$ Fix a linear order $<$ on the basis so that $x_i <  y_i$ for all $i < \omega$ and for given group elements $(d_i)_{i< \omega}$ and 
$$\{c_{u,v}: u, v \in \{x_i:  i< \omega\} \cup \{y_i: i < \omega\}, u<v, \{u,v\}\neq \{x_i,y_i\} \text{ for all }  i \}
$$ 
with $o(d_i)=p$ and $o(c_{u,v})=p^2$ we define the group
$$
W:=\bigoplus_{i < \omega}  \langle d_i \rangle \oplus \bigoplus_{u<v, \{u,v\}\neq \{x_i,y_i\} \forall i} \langle c_{u,v} \rangle.
$$
Now 
$$
W[p]=\{w\in W: pw=0\}=\bigoplus_{i < \omega}  \langle d_i \rangle \oplus \bigoplus_{u<v, \{u,v\}\neq \{x_i,y_i\} \forall i} \langle pc_{u,v} \rangle
$$ 
is an $\mathbb{F}_p$-vector space and we define a map $\alpha: V \times V \rightarrow W[p]$ on basis elements $u<v$ by \[
\alpha(u,v)=
\left\{
\begin{array}{ll}
d_i, & \text{if } (u,v)=(x_i,y_i),\\[2mm]
pc_{u,v}, & \text{otherwise}.
\end{array}
\right.
\] For basis elements $u,v$ we have $\alpha(u,u)=0$ and $\alpha(u,v)=-\alpha(v,u)$ if $v<u$. We then extend uniquely $\alpha$ on all pairs $(a,b) \in V \times V$ to an alternating bilinear form.

Now let $A:=V\times W$ with the group operation defined as $$(v,w)\cdot(v',w')=\left(v+v',w+w'+\frac{1}{2}\alpha(v,v')\right). $$ The form $\alpha$ has the following key property: \[
\text{For any }0\neq a\in V\text{ we have }\alpha(a,b)=0 \iff b\in \mathbb{F}_p a.\quad (\star)
\] Now, for any $(v,w), (v',w')\in A$, we have $[(v,w),(v',w')]=(0,\alpha(v,v'))$. So by ($\star$) we have $Z(A)=W$, and hence $A/Z(A)\cong V$. Again by ($\star$), for any non-central element $(v,w) \in A \setminus W$ we have $$C_A((v,w))=\{(v',w'):\alpha(v,v')=0\}=\mathbb{F}_pv \times W.$$ Whence $A$ is an \Mgp\ (in fact an $\mathfrak{M}_c$-group).

 Now consider the definable subgroup $L=A^p=\{ 0 \} \times pW$ of $A$. Note that $$pW= \bigoplus_{u<v, \{u,v\}\neq \{x_i,y_i\} \forall i}  \langle pc_{u,v} \rangle. $$ In $\mathbf{A}:=A/L$ we have that for basis elements $u$ and $v$ of $V$  $[\bar{u}, \bar{v}]= 0$ for $\{u,v\}\neq \{x_i,y_i\}$ and $[\bar x_i, \bar y_i]=\bar d_i\neq 0.$ Since $\bigoplus_{i < \omega}  \langle d_i \rangle \cap L=0$ we have that the elements $\bar d_i$ are linearly independent  in $\{0\}\times W \big /L$ and central elements of order $p$ in $\mathbf{A}$. Now consider any $m \in \mathbb{N}$ and partition a set of indices of size $m^2$ into blocks $I_1, \ldots, I_m$ each of size $m$. Then consider the elements 
 $$
 \bar{a}_j=\sum_{i\in I_j}\bar{x}_i \quad \text{ for any } j=\{1, \dots, m\}.
 $$ 
Setting $\mathbf{H}_0=\mathbf{A}$ define 
 $$\mathbf{H}_j=C_{\mathbf{A}}(\bar{a}_i, \ldots, \bar{a}_j).$$ 
 For any $\bar{a}=\sum_{i}\mu_i\bar{x}_i + \sum_i \lambda_i\bar{y}_i +z \in \mathbf{A}$, where $z\in W= Z(\mathbf{A})$, and fixed $j\in \{1,\ldots, m\}$, we have that $[\bar{a}_j, \bar{a}]=\sum_{i\in I_j}\lambda_i \bar{d}_i$. Since the elements $\bar d_i$ are independent we have that $\bar{a}\in \mathbf{H}_j$ if and only if $\lambda_i=0$ for all $i\in \bigcup_{k=1}^j I_k$. Hence two elements of $\mathbf{H}_{j-1}$ are in the same coset of $\mathbf{H}_j$ if and only if their coefficients $\lambda_i$ agree for $i\in I_j$. So a complete set of representatives is 
 $$\left\{\sum_{i\in I_j}\lambda_i\bar{y}_i: \lambda_i \in \mathbb{F}_p\right\},$$ 
 which has $p^{|I_j|}=p^m$ elements. Thus $[\mathbf{H}_{j-1}:\mathbf{H}_j]=p^m > m$ for every $j \leqslant m$. So $\mathbf{A}$ is not an $\widetilde{ \mathfrak{M}}_c$-group.\end{example}


\section{Main Theorem}\label{sec:MainThm}In this section we prove Theorem~\ref{Thm_main}. We start with several useful lemmas, as well as by proving that any locally nilpotent \Mgp\ is solvable (Proposition~\ref{Propo_LocNilMgpSol}). Throughout, we repeatedly apply (often without referring to them again) the facts  that almost centralisers are unchanged modulo a finite normal subgroup and that in $\widetilde{\mathfrak{M}}_c$--context we have uniform commensurability in almost centralizers.

\begin{lemma}\label{lemma_CentralizerOfCommutator}
 Let $G$ be an \Mgp~and $\{H_i: i =1, \dots, k\}$ be a finite set of normal subgroups of $G$. Then there is a finite normal subgroup $F$ of $G$ and for all $i=1, \dots, k$, a subgroup $K_i$ of  $H_i$ of finite index, a finite subset $S_i$ of $K_i$, and a finite subset $T_i$ of $H_i$ containing $S_i$ such that
        \[
        C_G(K_i/F) = \wt C_G(H_i/F) = C_G(S_i/F) \quad \text{and} \quad C_G(H_i/F)  = C_G(T_i/F).
        \]
\end{lemma}

\begin{proof}
We first show the following claim.

\begin{claim}
    There is a finite normal subgroup $F$ of $G$ and, for $i=1, \dots, k$, subgroups $K_i$ of $H_i$ of finite index such that $C_G(K_i/F) =\widetilde{C}_G(K_i/F)$. 
\end{claim}

\begin{proofclaim}
Let $F_0=1$. We show by induction on $i=1, \dots, k $ that there are finite normal subgroups $F_0 \leq F_1 \leq \dots \leq F_k$ of $G$ and subgroups $K_i$ of $H_i$ of finite index such that $C_G(K_i/F_i) =\widetilde{C}_G(K_i/F_i)$. Then setting $F=F_k$ the claim holds as   \[
    C_G(K_i/F_i) \leq C_G(K_i/F) \leq \widetilde{C}_G(K_i/F)=\wt C_G(K_i/F_i )= C_G(K_i/F_i).
    \]
So let $0<i \leq k$. We work in the \Mgp\ $\mathbf  G =G/F_{i-1}$. Set $$\mathbf H_i=H_iF_{i-1}/F_{i-1}.$$ Since $\mathbf G$ is an \Mgp\ the commensurability is uniform in all almost centralisers whence Symmetry (Lemma \ref{lemma_SpecialImmetry}) gives $\mathbf H_i \ls \wt{C}_{\mathbf G}(\wt{C}_{\mathbf G}(\mathbf H_i))$. Now set 
$$
\mathbf G_i :=\wt{C}_{\mathbf G}(\wt{C}_{\mathbf G}(\mathbf H_i)) \,\,\, {\rm and} \,\,\, \mathbf K_i:=\wt{C}_{\mathbf H_i}(\wt{C}_{\mathbf G}(\mathbf H_i))=\mathbf H_i\cap \mathbf G_i.
$$ 
Then $\mathbf K_i $ is a finite index characteristic subgroup of $\mathbf H_i$  whence $\wt{C}_{\mathbf G}(\mathbf K_i)=\wt{C}_{\mathbf G}(\mathbf H_i)$ and Fact~\ref{item_GenVonNeumannThm} (applied to $\mathbf K_i,\wt{C}_{\mathbf G}(\mathbf K_i)$) implies that $\mathbf F_i:=[\mathbf K_i,\wt{C}_{\mathbf G}(\mathbf K_i)]$ is a finite normal subgroup of $\mathbf G$.

We observe that $\widetilde{C}_{\mathbf G}(\mathbf K_i/\mathbf F_i)=C_{\mathbf G}(\mathbf K_i/\mathbf F_i)$ by noting the non-trivial inclusion. Let $\bar g \in \widetilde{C}_{\mathbf G}(\mathbf K_i/\mathbf F_i)=\wt{C}_{\mathbf G}(\mathbf K_i)$. Then $[\mathbf K_i, \bar g] \leq [\mathbf K_i, \wt{C}_{\mathbf G}(\mathbf K_i)] =\mathbf  F_i$. Thus $[\mathbf K_i, \bar g]/\mathbf F_i$ is trivial so $\bar g \in  C_{\mathbf G}(\mathbf K_i/\mathbf F_i)$, as desired.

Letting $F_i$ be the preimage of $\mathbf F_i$ in $G$ and $K_i$  be the preimage of $\mathbf K_i$ in $H_i$ finishes the proof of the induction step and the claim.
\end{proofclaim} 

Now let $i \in \{1, \dots, k\}$ be arbitrary. By the \Mcc\ in $G/F$, there are $d\in \mathbb{N}$ and a finite subset $R
$ of $ K_i$, such that for all $k \in K_i$ 
    \[
        |C_G(R /F) : C_G(R\cup\{ k \}/F)| <d.  
    \]
Thus $ K_i \leq \wt C_G^{\unif}(C_G(R/F))$ and by Lemma \ref{lemma_SpecialImmetry} and the claim above, we obtain 
    \[
    C_{G}(R/F) \ls  \wt C_{G}(K_i/F)= C_G(K_i/F) .
    \]
As $ R \subset K_i $, we have $C_G(K_i/F) \leqslant   C_{G}(R/F)$. So $|C_G(R /F): C_G(K_i/F)|$ is finite. Thus there is a finite subset $U$ of  $K_i$ such that 
    \[
    C_G(R \cup U/F) = C_G(K_i/F) = \wt C_G(K_i/F).
    \]
Similarly, since $|H_i:K_i|$ is finite, there is a finite subset $V$ of $H_i$ such that 
\[
C_G(R \cup U \cup V /F)= C_G(H_i/F).
\]
Setting $S_i=R \cup U$ and $T_i=S_i \cup V\cup V$ finishes the proof.
\end{proof}

\begin{remark}Lemma~\ref{lemma_CentralizerOfCommutator} still holds if the word `normal' is replaced by `characteristic' everywhere.
\end{remark}

From Lemma~\ref{lemma_CentralizerOfCommutator} we obtain immediately the following version, which is the one we need in our proof. Here we have $F\leqslant N$ as, in the proof of Lemma~\ref{lemma_CentralizerOfCommutator}, when $H_i=\gamma_i(N)$, one may inductively choose $F_i\leqslant N$.

\begin{corollary}\label{cor_CentralizerOfCommutator}
 Let $G$ be an \Mgp~and $N$ a normal subgroup of $G$. For any $k\in \N$ there is 
 a finite normal subgroup $F \leqslant N$ of $G$ and for all $i=1, \dots, k$, a subgroup $K_i$ of  $\gamma_i(N)$ of finite index,  a finite subset $S_i$ of $K_i$, and a finite subset $T_i$ of $\gamma_i(N)$ containing $S_i$ such that for all $i=1, \dots, k$
        \[
        C_G(K_i/F) = \wt C_G(\gamma_i(N)/F) = C_G(S_i/F) \quad \text{and} \quad C_G(\gamma_i(N)/F)  = C_G(T_i/F).
        \]
\end{corollary}

We will need the following Fact by Bryant for the next result.

\begin{fact}[{\cite[Lemma 2.5]{Bryant1979}}]\label{Fact_Bryant}
    Let $k\in \N$ and $G$ be a group and $P$ a subgroup of $G$. Suppose that $L$ is a subgroup of $P$ such that for all $i=1, \dots k$
        \[
        C_G(\gamma_i(L))=C_G(\gamma_i(P)).
        \]
    Then $C_G^k(L)=C_G^k(P)$.
\end{fact}

\begin{propo}\label{propo_Bftilda}
    Let $G$ be an \Mgp~and $N$ be any normal subgroup of $G$. For any $k\in \N$ there is a finite normal subgroup $F \leqslant N$ of $G$ and a finite subset $Y$ of $N$ such that for all $1 \leq i \leq k$     \[
        C_G^i(N/F) = C_{G}^i( Y/F).
        \]\end{propo}
\begin{proof}
Using Corollary \ref{cor_CentralizerOfCommutator} for the given $k \in \N$, we obtain a finite normal subgroup $F$ of $G$ and a finite subset $T_i \subset \gamma_i(N)$ such that 
    \[
    C_G(\gamma_i(N)/F)  = C_G(T_i/F)
    \]
for $1\leq i \leq k$. Then we can find a finite subset $Y_i$ of $N$ such that $T_i \subset \gamma_i(\langle Y_i\rangle)$. For $Y =  Y_1\cup \dots\cup Y_k$ and $i=1, \dots k$, we have that 
    \[
    C_G(\gamma_i(N)/F) \leq C_G(\gamma_i(\langle Y\rangle)/F) \leq C_G(T_i/F) {=} C_G(\gamma_i(N)/F).
    \]Thus $C_G(\gamma_i(N)/F) = C_G(\gamma_i(\langle Y \rangle)/F)$ so by Fact \ref{Fact_Bryant} in $G/F$, successively for \(i=1,\ldots,k\), we obtain
    \[
    C^i_{G}(N/F)=C_{G}^i(\langle Y\rangle/F)=C_{G}^i( Y/F),
    \] as claimed. \end{proof}

\begin{propo}\label{Propo_LocNilMgpSol}
    Let $G$ be a locally nilpotent \Mgp. Then $G$ is solvable.
\end{propo}

\begin{proof} Towards a contradiction, assume that $G$ is non-solvable. Using the \Mcc\ we may pass to a finite intersection of centralizer of $G$ and assume that $G$ remains non-solvable but every centralizer of infinite index is solvable: If there is an element $g\in G$ so that $C_G(g)$ is non-solvable and $[G:C_G(g)]$ is infinite then replace $G$ by $C_G(g)$. By  \Mcc\ this procedure terminates after finitely many steps. Note additionally that any finite index subgroup of $G$ is non-solvable, for otherwise $G$ would be solvable-by-finite which is not possible by local nilpotency. 

Using Fact~\ref{item_GenVonNeumannThm}, it is standard to show that there are a finite normal subgroup $F$ of $G$ and a finite index subgroup $H$ of $G$ so that $\widetilde{Z}(H/(F\cap H))=Z(H/(F\cap H))$: Take $F=[\widetilde{C}_G(\widetilde{Z}(G)), \widetilde{Z}(G)]$ and $H=\widetilde{C}_G(\widetilde{Z}(G))\cap C_G(F)$. Now the locally nilpotent quotient $L:=H/(F\cap H)$ is still a \Mgp. As $F$ is finite, $H$ is of finite index and $G$ is locally nilpotent, $L$ remains non-solvable and additionally every centralizer of infinite index will be solvable. Moreover, as $Z(L)=\wt Z(L)$, we obtain that the centralizer of any non-central element in $L$ has infinite index and hence is solvable. By Proposition~\ref{propo_Bftilda} (with $N=L$ and $k=2$) there is a finite normal subgroup $M$ of $L$ and a finite subset $Y$ of $L$ so that $C^2_{L}(L/M)=C^2_{L}(Y/M)$. As $M$ is finite and $\wt Z(L)= Z(L)$, we obtain that $C_{L}(L/M)=Z(L)$. Moreover, $M$ is contained in the almost center, thus in the center, so we have $$C^2_{L}(Y/M)=C^2_{L}(L/M)=C_{L}(L/Z(L))=Z_2(L) .$$ But, since $L$ is locally nilpotent non-abelian and $Y$ is finite, it is clear that $C^2_{L}(Y/M)
\neq Z(L).$ So $Z_2(L)\neq Z(L)$. Now take $u \in Z_2(L) \setminus Z(L)$. Then $C_{L}(u)$ is solvable and is the kernel of the map $L \to Z(L), \ g \mapsto [g,u] $. So $L/C_{L}(u)$ is abelian and hence $L$ is solvable -- a contradiction.
\end{proof}

We will need the following fact for our next result. As in \cite{Derakhshan-Wagner1997}, when $G$ acts on $A$, we talk about centralizers as in $A\rtimes G$.

\begin{fact}[{\cite[Lemma 3]{Derakhshan-Wagner1997}}]\label{Fact_DerakshanWagner}
    Let $G$ be an abelian group acting on an abelian group $A$. Suppose that there are finitely many elements $g_1, \dots, g_k$ in $G$ such that $C_A(G)= C_A(g_1,\dots,g_k)$. Let $a\in A$ and suppose that for all $i=1, \dots k$, there is some $m_i \in \N$ with $(g_i-1)^{m_i} a =0$. Then $a \in C^m_A(G)$ with $m=1+ \sum_{i=1}^k (m_i-1)$.
\end{fact}

Below, a \emph{commutator identity} $w(x, v)$ means an iterated commutator of the form $[x, y, z_1,\ldots, z_n]$ with $z_i\in \{x,y\}$.
 
\begin{lemma}\label{propo_SolMgpCommCondNilByFinite}
Let $G$ be a solvable \Mgp\ such that for every $g \in G$ there is a commutator identity $w$ so that $w(gh,g)=1$ holds for all $h \in G$. Then $G$ is finite-by-nilpotent and nilpotent-by-finite. 
\end{lemma}

\begin{proof}First note, that is it enough to show that $G$ is finite-by-nilpotent: Let $F$ be a finite normal subgroup of $G$ such that $G/F$ is nilpotent of class $c$. Then $C_G(F)$ has finite index in $G$ and $F \cap C_G(F) \leq Z(C_G(F))$. Thus $C_G(F)$ is nilpotent of class at most $c+1$.

As $G$ is solvable, by induction on the derived length, we may assume that the derived subgroup $G'$ is finite-by-nilpotent. So let $D$ be the finite normal subgroup of $G'$ so that $G'/D$ is nilpotent of class $d$. Then set $F_0:=\gamma_{d+1}(G') \leqslant D$; now $F_0$ is normal in $G$ and $G'/F_0$ remains nilpotent. We will show by induction on $0<i \leqslant d$ that there are finite normal subgroups $F_i\supset F_{i-1}$ of $G$ and $k_i \in \N$ such that $C^i_{G'}(G'/F_{0}) \leqslant C^{k_i}_G(G/F_i)$. 

Trivially, $C^0_{G'}(G'/F_0)=F_0 = C^0_G(G/F_0)$. Assume there is a finite normal subgroup $F_i$ of $G$ and $k_i \in \N$ such that $$C^i_{G'}(G'/F_{0}) \leq C^{k_i}_G(G/F_i).$$  Applying Proposition \ref{propo_Bftilda} to $\mathbf{G}=G/F_i$ and $k_i+1$, we obtain a finite
normal subgroup $\mathbf{F}_{i+1}\trianglelefteq\mathbf{G}$ and a 
finite subset $\mathbf{Y}\subseteq\mathbf{G}$ such that
\[
C_{\mathbf{G}}^\ell(\mathbf{G}/\mathbf{F}_{i+1})
=
C_{\mathbf{G}}^\ell(\mathbf{Y}/\mathbf{F}_{i+1})
\]
for all $1\leq\ell\leqslant k_i+1$. Let $F_{i+1}$ be the preimage of $\mathbf F_{i+1}$, and choose a finite set $Y=\{y_1,\ldots,y_r\}\subseteq G$ mapping onto $\mathbf Y$. Then $F_{i+1}$ is a finite normal subgroup
of $G$ containing $F_i$, $Y$ is finite, and
\[
C_G^\ell(G/F_{i+1})
=
C_G^\ell(Y/F_{i+1})
\]
for all $1\leq\ell\leq k_i+1$.

Let $B:=C^{i+1}_{G'}(G'/F_{0})$ and $D:=C^{k_i}_G(G/F_{i+1})$. By inductive hypothesis and definition of the groups involved, we obtain that
\[[B,B]  \leq [B,G'] \leqslant C^{i}_{G'}(G'/F_{0})  \overset{\text{IH}}\leqslant C^{k_i}_G(G/F_{i}) \leqslant D.\] 
Hence the quotient $A:=B/D$ is abelian and $G'$ acts trivially by conjugation on $A$. 

We consider the action of the abelian group $G/G'$ on $A$ by conjugation. Given $a=bD\in A$, we have that $a\in C_A(G/G')$ precisely when $[b,G] \leqslant D$. By the above we have $C_G(G/D)=C_G(Y/D)$, so $a\in C_A(G/G')$ precisely when $a\in C_A(y_1G',\ldots, y_rG')$. Furthermore, by our assumption, for any $j=1, \dots, r$, there is a commutator condition $w_j$ such that $w_j(y_jh,y_j) =1$ for all $h \in G'$. 

Now let $b \in B \leq G'$ any element. To finish the induction step, it is left to show, that $b \in  C^{k_{i+1}}_{G}(G/F_{i+1})$ for some $k_{i+1} \in \N$. 
Note that $[y_jb, y_j] = [ b, y_j]$ and the actions of $y_i$ and $y_ib$ on $b D \in A$ agree.
Hence in the group ring notation the identity $w_j(y_jh,y_j)=1$ becomes $(y_j-1)^{m_j}bD=0$, where $m_j$ is the number of commutators in $w_j$. Then put $m=1 + \sum_{j=1}^{r}(m_j-1)$ and $k_{i+1}= k_i+m$. By Fact \ref{Fact_DerakshanWagner} we get $bD \in C^m_{A}(G/G')$, whence $b \in C^{k_i+m}_{G}(G/F_{i+1})$ as wanted.

Now letting $i=d$, we obtain a finite normal subgroup $F=F_d$ of $G$ such that $G' =  C^d_{G'}(G'/F_0) \leq C^{k_d}_G (G/F)$. So $G/ C^{k_d}_G (G/F)$ is abelian and hence $G/F = (C^{k_d+1}_G (G/F))/F=Z_{k_d+1}(G/F)$ is nilpotent of class at most $k_d+1$.
\end{proof}

\begin{theorem}\label{Thm_main}
    Let $G$ be an \Mgp. Then the Fitting subgroup of $G$ is nilpotent.
\end{theorem}

\begin{proof}
    Clearly $F(G)$ is locally nilpotent whence it is solvable by Proposition \ref{Propo_LocNilMgpSol}. Now for any $f \in F(G)$ there is a normal nilpotent subgroup $K$ of class $c$ that contains $f$. Thus for any $h \in F(G)$, we have that $[h,f] \in K$ and thus $[fh,_{c+1} f] = [h,_{c+1} f]=1$. So by Lemma \ref{propo_SolMgpCommCondNilByFinite} $F(G)$ is nilpotent-by-finite. As $F(G)$ is the Fitting group, representatives of the finite quotient lie in a normal nilpotent subgroup of $G$. Using Fittings Theorem, one obtains that $F(G)$ is indeed nilpotent.
\end{proof}

\addcontentsline{toc}{section}{References}    
\bibliographystyle{plain}
\bibliography{radical}

\end{document}